\documentclass[12pt,twoside,reqno]{amsart}

\usepackage[T2A]{fontenc}
\usepackage{amssymb}
\usepackage{amsmath}
\usepackage{mathrsfs}
\usepackage{graphicx}

\def\H{{\mathcal H}}
\def\R{{\mathbb R}}
\def\N{{\mathbb N}}

\def\K{{\mathcal{K}}}

\def\M{{\mathcal{M}}}
\def\Mh{{\mathsf{M}_h}}
\def\Hh{{\mathsf{H}_h}}
\def\d{\delta}
\def\D{\Delta}

\def\e{\varepsilon}
\def\f{\varphi}

\def\a{\alpha}

\newtheorem{theorem}{Theorem}[section]

\newtheorem{remark}[theorem]{Remark}

\numberwithin{equation}{section}

\theoremstyle{definition}
\newtheorem{definition}{Example}[section]

\begin{document}

\title {On Hausdorff content and measure\\ of symmetric generalized Cantor sets}

\author{Vladimir Eiderman}
\address{Department of  Mathematics, Indiana University, Bloomington IN, Retired Faculty}
\email{veiderma@iu.edu,\ vladimireiderman@gmail.com}

\begin{abstract}
We consider Cantor sets in $\R^d,\ d\ge1$, of the form $E=\bigcap_{N=0}^\infty E_N$, where $E_N=E^{(N)}\times\cdots\times E^{(N)}$, $E^{(N)}\subset\R^1$; in the construction of $E^{(N)}$, each closed interval of generation $j-1$ contains $k_j$ uniformly distributed closed intervals of generation $j$, all of the same length $l_j$, with gaps of size $y_j$ between them. We obtain a two-sided estimate of the Hausdorff measure $\mathsf H_h(E)$ for any gauge function $h$, for which $h(t)t^{-d},\ t>0$, is nonincreasing. In the case where $\mathsf H_h$ is defined via coverings by cubes, the function $h^{1/d}$ is concave, and $y_{j+1}\leq y_j$, the equality $\mathsf H_h(E)=\liminf_{j\to\infty}(k_0\cdots k_j)^dh(l_j)$ is obtained. It's derived from the corresponding result for the Hausdorff content of the sets $E_N$.
\end{abstract}
\maketitle

\section{Introduction}\label{introd}

Let us introduce the main object of the paper -- symmetric generalized Cantor sets in $\R^d,\ d\ge1$. Let a sequence $\{k_j\}_{j=0}^\infty$ of positive integers and a sequence $\{l_j\}_{j=0}^\infty$ of positive numbers be given, and
$$
k_0=1,\quad k_j\geq2,\quad k_jl_j< l_{j-1},\ j\geq1.
$$
Choose a closed interval $E^{(0)}\subset\R^1$ of length $l_0$; for the sake of definiteness, let $E^{(0)}=[0,l_0]$. On $E^{(0)}$ we place $k_1$ closed intervals $E_n^{(1)}$ of the same length $l_1$ in such a way that the left endpoint of $E_1^{(1)}$ coincides with the left endpoint of $E^{(0)}$, the right endpoint of $E_{k_1}^{(1)}$ coincides with the right endpoint of $E^{(0)}$, and the distances $y_1$ between adjacent intervals $E_n^{(1)}$ and $E_{n+1}^{(1)}$ are independent of $n$. Let $E^{(1)}=\bigcup_{n=1}^{k_1}E_n^{(1)}$.

Further, on each interval $E_n^{(1)}$ we place $k_2$ closed intervals $E_i^{(2)}$ of length $l_2$ in an analogous way. We obtain $k_1k_2$ closed intervals $E_i^{(2)}$ with union denoted by $E^{(2)}$: $E^{(2)}=\bigcup_{i=1}^{k_1k_2}E_i^{(2)}$. Continuing this process, we obtain a sequence of sets $E^{(N)}$; the set $E^{(N)}$ consists of $k_0k_1\cdots k_N$ closed intervals $E_i^{(N)}$ of length $l_N$. Each interval $E_n^{(j-1)}$ contains $k_j$ uniformly distributed intervals $E_i^{(j)}$, all of the same length $l_j$, with gaps of size $y_j=(l_{j-1}-k_jl_j)/(k_j-1)$ between them. Let $E_N=E^{(N)}\times\cdots\times E^{(N)}$, and let $E=\bigcap_{N=0}^\infty E_N$; here and in what follows, the Cartesian products contain $d$ factors. The set $E=E(\{k_j\},\{l_j\})$ thus constructed is called {\it a symmetric generalized Cantor set}.

By {\it a gauge function} we understand a continuous increasing function $h(t),\ t\ge0$, such that $h(0)=0$. {\it The Hausdorff $h$-content} $\M_h(G)$ and {\it the Hausdorff $h$-measure} $\H_h(G)$ of a set $G\subset\R^d$ are defined by
$$\aligned
\M_h(G)&=\inf\sum_i h(r_i),\\
\H_h(G)&=\lim_{\d\to0}\bigg\{\inf_{r_i\leq\d}\sum_i h(r_i)\bigg\},
\endaligned$$
where the infimum is taken over all coverings of $G$ by at most countably many balls with radii $r_i$ in the case of $\M_h(G)$, and with radii $r_i$ not exceeding $\d$ in the case of $\H_h(G)$. Note that $\M_h$ and $\H_h$ vanish simultaneously.

We will work with the following modifications $\Mh$ and $\Hh$ of $\M_h$ and $\H_h$:
$$\aligned
\Mh(G)&=\inf\sum_i h(a_i),\\
\Hh(G)&=\lim_{\d\to0}\bigg\{\inf_{a_i\leq\d}\sum_i h(a_i)\bigg\},
\endaligned$$
where instead of coverings by balls we consider coverings of $G$ by cubes with edges of length $a_i$ parallel to the coordinate axes. Obviously, these versions are comparable to each other, but the modification will allow us to obtain exact equalities for $\Mh$ and $\Hh$. It is easy to see that the balls and cubes in the coverings can be assumed to be either open or closed. We shall assume them to be closed, unless stated otherwise.

Our goal is to obtain the most accurate estimates possible for $\Mh$ and $\Hh$ under minimal conditions on the function $h$. Estimates for Cantor-type sets are of great importance for various problems in geometry and analysis (see for example \cite{Ca}); the relevant literature is quite extensive. We do not aim to provide an exhaustive survey and instead cite only a few works that are directly related to the problem at hand.

The problem in question was studied in \cite{E1}, where an estimate
\begin{equation}\label{f11}
Q_1\liminf_{j\to\infty}(k_0\cdots k_j)^dh(l_j)\leq \H_h(E)\leq Q_2\liminf_{j\to\infty}(k_0\cdots k_j)^dh(l_j)
\end{equation}
was obtained \cite[Theorem 3.1]{E1}. Note that the upper bound is trivial, with $Q_2$ depending only on $d$. The challenge lies in establishing a lower bound. It was pointed out in \cite{E1} that such a lower bound does not hold without additional conditions on $h$; it is straightforward to construct a gauge function $h$ and a set $E=E(\{k_j\},\{l_j\})$ such that $h(l_j)=(k_0\cdots k_j)^{-d}$, but $\H(E)=0$ -- see \cite[Lemma 3.2]{E1}. However, the conditions on $h$ identified in \cite{E1} were highly restrictive. For instance, in the case of power functions $h(t)=t^\a$, these conditions were satisfied only for bounded sequences $\{k_j\},\ k_j\leq B$, and $Q_1$ depended on $B$. From these estimates, one can easily derive the well-known formula for the Hausdorff dimension $s$:
$$
s=\liminf_{j\to\infty}\frac{d\log(k_0\cdots k_j)}{-\log l_j}.
$$
Later estimates \eqref{f11} were derived in \cite{FRW} (though in equivalent terms) with an absolute constant $Q_1$ and $Q_2=1$, but only for the case $d=1$ and $h(t)=t^s$. In this case, under an additional condition $y_{j+1}\leq y_j,\ j\geq1$, the exact equality
$$
\Hh(E)=\liminf_{j\to\infty}(k_0\cdots k_j)h(l_j)
$$
was obtained in \cite{QRS} (obviously, in the case $d=1$ and $h(t)=t^s$ the analogous equality holds for $\H_h$ as well). Without the condition $y_{j+1}\leq y_j,\ j\geq0$, the statement is incorrect even for $k_j\equiv2$ -- see \cite[Example 3]{QRS}. This condition was relaxed in \cite{Q}. Some results on dimension of a more general class of one-dimensional Cantor-type sets were obtained in \cite{FWW}. C.~Qu nd Z.~Zhou \cite{QZ} determined the Hausdorff measure for a certain class of Cantor-type sets in $\R^d$, but, once again, only for power gauge functions. Meanwhile, it is important to have a more refined scale of functions than just power ones (for example, in problems involving the comparison of capacitive and metric characteristics of sets).

Throughout the work we assume the following to be completed:
\begin{equation}\label{f12}
\text{the function}\ h(t)/t^d\ \text{is nonincreasing as}\ t>0.
\end{equation}
This is a natural condition which is actually not a restriction at all. It was proved in \cite[Proposition 5.18, p.~133]{AH}, that, for any gauge function $h$, either the Hausdorff content (and, consequently, the Hausdorff measure) vanishes for all sets in $\mathbb{R}^d$, or there exists another ``corrected'' gauge function $h^\ast$ such that the ratio $h^\ast(t)/t^d$ is non-increasing and for which Hausdorff contents $\M_h$ and $\M_{h^\ast}$ are comparable up to a constant of comparison depending only on $d$.

 We start with estimation of the Hausdorff content.

\begin{theorem}\label{th11}
Under condition \eqref{f12},
\begin{equation}\label{f13}
3^{-d}L\leq \Mh(E_N)\leq L,\ \ \text{where}\ L=\min_{0\leq j\leq N}(k_0\cdots k_j)^dh(l_j).
\end{equation}
\end{theorem}

The constant $3^{-d}$ is not sharp but cannot be replaced by 1 -- see details below. Under stronger assumptions on $h$ and $E_N$, we obtain the exact equality.

\begin{theorem}\label{th12}
Suppose that the function $h^{1/d}(t)$ is concave, and $y_{j+1}\leq y_j,\ j=1,\dots,N-1$. Then
\begin{equation}\label{f14}
\Mh(E_N)= L,\ \ \text{where}\ L=\min_{0\leq j\leq N}(k_0\cdots k_j)^dh(l_j).
\end{equation}
\end{theorem}
It is easy to see that the concavity of $h^{1/d}$ implies non-increasing of $h^{1/d}(t)/t$ and hence implies \eqref{f12}, but the converse does not hold. Example \ref{ex31} in Section \ref{sect3} shows that the concavity condition in Theorem \ref{th12} and Theorem \ref{th13} below cannot be relaxed and replaced by \eqref{f12} even for self-similar sets on the line. But this condition does not seem to be very restrictive; it is satisfied by a wide class of functions, for example, functions of the form $h=t^\a\log^\beta\frac1t$, $\a\in(0,d),\ \beta\in\R$, for positive $t$ close to 0. Note that the concavity condition on $h^{1/d}$ in the construction of Cantor sets in $\R^d$ appeared already in \cite[Lemma~7.2]{MH}.

From Theorems \ref{th11}, \ref{th12} we derive analogous results for the Hausdorff content and the Hausdorff measure of a generalized symmetric Cantor set $E=E(\{k_j\},\{l_j\})$.
\begin{theorem}\label{th13}
Under condition \eqref{f12},
\begin{align}
3^{-d}L_1&\leq \Mh(E)\leq L_1,\ \ \text{where}\ L_1=\inf_{0\leq j<\infty}(k_0\cdots k_j)^dh(l_j),\label{f15}\\
3^{-d}L_2&\leq \Hh(E)\leq L_2,\ \ \text{where}\ L_2=\liminf_{j\to\infty}(k_0\cdots k_j)^dh(l_j).\label{f16}
\end{align}
Moreover, if the function $h^{1/d}(t)$ is concave and $y_{j+1}\leq y_j,\ j=1,2,\dots$, then
\begin{align}
\Mh(E)&=\inf_{0\leq j<\infty}(k_0\cdots k_j)^dh(l_j),\label{f17}\\
\Hh(E)&=\liminf_{j\to\infty}(k_0\cdots k_j)^dh(l_j).\label{f18}
\end{align}
\end{theorem}

Obviously, \eqref{f16} implies \eqref{f11} with $Q_1,Q_2$ depending only on the dimension $d$.

We prove Theorems \ref{th11}, \ref{th12} in Section \ref{sect2} and Theorem \ref{th13} in Section \ref{sect3}.

\section{Proof of Theorems \ref{th11} and \ref{th12}}\label{sect2}

\begin{proof}[{\bf Proof of Theorem \ref{th11}}] The upper bound in \eqref{f13} follows immediately from the obvious fact that the $(k_0\cdots k_j)^d$ cubes constituting the set $E_j$ can be used as a covering.

Let us prove the lower bound. As in a number of previous works, we introduce a probability measure $\mu$ on $E_N$ that is uniformly distributed over each of the $(k_0\cdots k_N)^d$ cubes $E_{N,i}$ constituting $E_N$, so that $\mu(E_{N,i})=(k_0\cdots k_N)^{-d}$. Consider a covering of the set $E_N$ by cubes $K_j$ with edge length $a_j$. It suffices to establish that for any one of these cubes
\begin{equation}\label{f21}
h(a_j)\geq 3^{-d}L\mu(K_j).
\end{equation}
Indeed, summing the inequalities \eqref{f21} over $j$ we arrive at \eqref{f13}.

We divide the cubes $K_j$ into two groups $\K_1$ and $\K_2$:
$$
\K_1:=\{K_j:\ a_j>l_N\},\quad \K_2:=\{K_j:\ a_j\leq l_N\}.
$$
Let's first consider a cube $K_j\in\K_1$. If $a_j>l_0$, then $h(a_j)>h(l_0)\geq L\geq L\mu(K_j)$, and we have \eqref{f21}.

Suppose now that $a_j\leq l_0$. For the sake of simpler notation, we shall henceforth omit the subscript $j$. There is a positive integer $m\in[1,N]$ such that $l_m<a\leq l_{m-1}$. On each interval $E_i^{(m-1)}$, there are $k_m-1$ intervals $E_n^{(m)}$ of length $l_m$, each followed by a gap of length $y_m$ to its right, plus one (rightmost) interval $E_n^{(m)}$. Let us divide each interval $E_i^{(m-1)}$ into $k_m$ equal subintervals $S_p^{(m)}$ of length
$$
\tau_m:=\frac{l_{m-1}}{k_m}=\frac{k_ml_m+(k_m-1)y_m}{k_m}=l_m+\bigg(1-\frac1{k_m}\bigg)y_m.
$$
It is easy to see that the closure of each of these subintervals $S_p^{(m)}$ contains one interval $E_n^{(m)}$ and does not intersect any of the others $E_n^{(m)}$. An interval of length $a$ contains at most $a/\tau_m$ of subintervals $S_p^{(m)}$; furthermore, it may intersect one additional subinterval $S_p^{(m)}$ on either side. That's why an interval of length $a$ intersects at most
$$
\frac{a}{\tau_m}+2=\frac{k_ma}{l_{m-1}}+2
$$
intervals $E_n^{(m)}$.
Thus, the cube $K$ intersects at most $(k_ma/l_{m-1}+2)^d$ cubes in $E_m$, the measure of each of which is equal to $(k_0\cdots k_m)^{-d}$. Hence,
\begin{equation}\label{f22}
\mu(K)\leq\bigg(\frac{k_ma}{l_{m-1}}+2\bigg)^d(k_0\cdots k_m)^{-d}\leq
\begin{cases}
			(3a/l_{m-1})^d(k_0\cdots k_{m-1})^{-d}, & \text{if $k_ma\geq l_{m-1}$}\\
            3^d(k_0\cdots k_{m})^{-d}, & \text{if $k_ma< l_{m-1}$}.
		 \end{cases}
\end{equation}
Since $a\leq l_{m-1}$, by \eqref{f12} we have
$$
h(a)\geq\bigg(\frac{a}{l_{m-1}}\bigg)^dh(l_{m-1})\geq\bigg(\frac{a}{l_{m-1}}\bigg)^d(k_0\cdots k_{m-1})^{-d}L.
$$
From this and \eqref{f22} we immediately obtain that for $k_ma\geq l_{m-1}$,
\begin{equation}\label{f23}
h(a)\geq3^{-d}\mu(K)L.
\end{equation}

Since $a>l_m$,
$$
h(a)>h(l_m)\geq(k_0\cdots k_{m})^{-d}L.
$$
In the case $k_ma< l_{m-1}$, this inequality and \eqref{f22} once again lead to \eqref{f23}. Thus, for cubes $K_j\in\K_1$, the relation \eqref{f21} is proved.

Consider now a cube $K$ in $\K_2$. Since $a\leq l_N$, the condition \eqref{f12} yields
$$
h(a)\geq\frac{a^d}{l_N^d}h(l_N)\geq L\frac{(k_0\cdots k_N)^{-d}}{l_N^d}a^d\geq L\mu(K).
$$
The last inequality follows from the fact that the density of $\mu$ on each cube $E_{N,i}$ in $E_N$ equals $(k_0\cdots k_N)^{-d}l_N^{-d}$, this is the maximum density of $\mu$ at any point, and the volume of $K$ equals $a^d$. Theorem \ref{th11} is proved.
\end{proof}

\begin{proof}[{\bf Proof of Theorem \ref{th12}}] We define the piecewise linear function $\f(t),\ t\geq0$, in the following way:
\begin{equation}\label{f24}
\f(t)=\begin{cases}(k_0\cdots k_N)^{-1}l_N^{-1}t, & 0\leq t\leq l_N,\\
			(k_0\cdots k_m)^{-1}[(l_m+y_m)^{-1}(t-l_m)+1], & l_m\leq t\leq l_{m-1},\ m=N,N-1,\dots,1,\\
            1, & t\geq l_0.
		 \end{cases}
\end{equation}
This function is continuous, which means the definition is correct. Indeed, since
$$
l_m-l_{m+1}=(k_{m+1}-1)(l_{m+1}+y_{m+1}),\ m=0,\dots,N-1,
$$
we get
\begin{multline}\label{f24'}
\lim_{t\to l_m-0}\f(t) =(k_0\cdots k_{m+1})^{-1}[(l_{m+1}+y_{m+1})^{-1}(l_m-l_{m+1})+1]\\
=(k_0\cdots k_{m+1})^{-1}k_{m+1}
=(k_0\cdots k_{m})^{-1}=\lim_{t\to l_m+0}\f(t)=\f(l_m),\ \ m=0,\dots,N-1.
\end{multline}
The continuity of $\f(t)$ at $t=l_N$ is obvious. Moreover, $\f(t)$ is concave. To see that, we compare the slopes $\a_m$ of the line segments that make up the graph of the function $\f(t)$ as $l_m\leq t\leq l_{m-1}$. The inequality
$$
l_m+y_m=k_{m+1}(l_{m+1}+y_{m+1})+y_m-y_{m+1}> k_{m+1}(l_{m+1}+y_{m+1})
$$
implies
\begin{align*}
\a_m& =\frac{(k_0\cdots k_{m})^{-1}}{l_{m}+y_{m}}<\frac{(k_0\cdots k_{m+1})^{-1}}{l_{m+1}+y_{m+1}}=\a_{m+1},\ \ m=1,\dots,N-1;\\
\a_N& =\frac{(k_0\cdots k_{N})^{-1}}{l_{N}+y_{N}}<\frac{(k_0\cdots k_{N})^{-1}}{l_{N}};
\end{align*}
the latter is the slope of the graph for $t\in [0, l_N]$. The concavity of $\f$ is proved.

Let $\nu$ be a probability measure in $\R^1$ supported on $E_N$ that is uniformly distributed over each of the $(k_0\cdots k_N)$ closed intervals $E_i^{(N)}$ constituting $E^{(N)}$, so that $\nu(E_i^{(N)})=(k_0\cdots k_N)^{-1}$. We may assume that $E^{(0)}=[0,l_0]$. Let $$\xi(x)=\nu([0,x]),\ x\geq0.$$
We prove that
\begin{equation}\label{f25}
\xi(x)\leq\f(x),\ x\geq0.
\end{equation}
By definition, $\xi(x)=\f(x)=1$ as $x\geq l_0$. For $x\in[0,l_0]$ we will carry out the proof by induction on $m=N,N-1,\dots,1$. Obviously, $\xi(x)=\f(x)$ for $x\in[0, l_N]$. Suppose that \eqref{f25} holds on the interval $[0,l_m]$ for some $m,\ N\geq m\geq1$. Prove that \eqref{f25} also holds on $[0,l_{m-1}]$. For brevity, let us set $x_p=p(l_m+y_m)$.

For every integer $p\in[1, k_m]$, the interval $[0,x_p-y_m]$ contains $p$ intervals $E_i^{(m)}$, and $\nu(E_i^{(m)})=\nu([0,l_m])=\xi(l_m)$. Hence,
$$
\xi(x_p-y_m) =p\xi(l_m)=p(k_0\cdots k_m)^{-1}=\f(x_p-y_m);
$$
the last equality follows directly from \eqref{f24}, since $x_p-y_m-l_m=(p-1)(l_m+y_m)$. In particular, $\xi(l_{m})=\f(l_{m})$ because $x_1-y_m=l_m$.

Choose $x\in[l_m,l_{m-1}]$. If $x\in[x_p-y_m,x_p]$ for some $p\in[1, k_m]$ (that is $x$ is located in a gap between the intervals $E_i^{(m)}$ including their endpoints), then
$$
\xi(x)=\xi(x_p-y_m)=\f(x_p-y_m)\leq\f(x).
$$
Suppose now that $x\in(x_p,x_p+l_m)$. Obviously, $x_p+l_m=x_{p+1}-y_m$. The distribution of the measure $\nu$ on each interval $[x_p,x_p+l_m]$, $p=0,\dots,k_m-1$, is the same as on $[0,l_m]$. Therefore, $\nu([x,x_p+l_m])=\nu([x-x_p,l_m])$. Since $x-x_p\in[0,l_m]$, by the induction hypothesis $\xi(x-x_p)\leq\f(x-x_p)$. Hence,
\begin{align*}
\xi(x)& =\xi(x_p+l_{m})-\nu([x,x_p+l_m])=\xi(x_{p+1}-y_{m})-\nu([x-x_p,l_m])\\
&=\f(x_{p+1}-y_{m})-\xi(l_m)+\xi(x-x_p)\leq\f(x_p+l_{m})-\f(l_m)+\f(x-x_p)\leq\f(x).
\end{align*}
The last inequality follows from the concavity of $\f$. Indeed, due to concavity of $\f$, the function $\f(t+x_p)-\f(t)$ does not increase as $t\geq0$. Since $0<x-x_p< l_m$, this implies
$$
\f(l_{m}+x_p)-\f(l_m)\leq\f((x-x_p)+x_p)-\f(x-x_p).
$$
Thus, the inequality \eqref{f25} is proven.

The next step is to show that
\begin{equation}\label{f26}
\nu(I)\leq\xi(a)
\end{equation}
for every interval $I\subset\R^1$, where $a$ is the length of $I$. If $a\geq l_0$, then $\nu(I)\leq1=\xi(a)$. Now consider the case $l_N\leq a<l_0$. Let $m$ be such that $l_m\leq a<l_{m-1},\ m\in[1,N]$. Denote by $p_m$ the number of closed intervals $E_n^{(m)}\subseteq[0,a]$. If $a$ falls between the intervals $E_n^{(m)}$ including their endpoints, that is if
$$
a\in[ p_m(l_m+y_m)-y_m,\,p_m(l_m+y_m)],
$$
then we set $M:=m$ and $r:=a+y_m-p_m(l_m+y_m)$. Obviously, $0\leq r\leq y_m,\ 1\leq p_m\leq k_m-1$. Otherwise, that is if
$$
a\in( p_m(l_m+y_m),\,p_m(l_m+y_m)+l_m),
$$
we consider the interval $[u_1,a]$, where $u_1=p_m(l_m+y_m)$. The endpoint $a$ falls into a certain interval $E_n^{(m)}$, and $u_1$ coincides with the left endpoint of this interval $E_n^{(m)}$. To $[u_1,a]$ we apply the same procedure. Namely, denote by $p_{m+1}$ the number of closed intervals $E_i^{(m+1)}\subseteq[u_1,a]$ (possibly $p_{m+1}=0$). If $a$ falls between the intervals $E_i^{(m+1)}$, including their endpoints, that is if
$$
a\in [p_m(l_m+y_m)+p_{m+1}(l_{m+1}+y_{m+1})-y_{m+1},\,p_m(l_m+y_m)+p_{m+1}(l_{m+1}+y_{m+1})],
$$
then we set $M:=m+1$ and $r:=a+y_{m+1}-p_m(l_m+y_m)-p_{m+1}(l_{m+1}+y_{m+1})$. Obviously, $0\leq r\leq y_{m+1}$. Otherwise, that is if
$$
a\in (p_m(l_m+y_m)+p_{m+1}(l_{m+1}+y_{m+1}),\,p_m(l_m+y_m)+p_{m+1}(l_{m+1}+y_{m+1})+l_{m+1}),
$$
we consider the interval $[u_2,a]$, where $u_2=p_m(l_m+y_m)+p_{m+1}(l_{m+1}+y_{m+1})$, and so on. Two cases are possible.

1. The point $a$ does not belong to the interior of $E^{(N)}$. Then the procedure will be terminated at some step and we get
\begin{multline}\label{f27}
a=\sum_{i=m}^M p_i(l_i+y_i)-y_M+r,\text{\ where }m\leq M\leq N,\ 0\leq r\leq y_M,\\
1\leq p_m\leq k_m-1,\ 0\leq p_i\leq k_i-1 \text{ as } m<i\leq M.
\end{multline}

2. The point $a$ belongs to the interior of $E^{(N)}$. Then in $(N-m+1)$ steps we get the interval $[u_{N-m+1},a]$, where $u_{N-m+1}$ coincides with the left endpoint of a certain interval $E_i^{(N)}$ and $r:=a-\sum_{i=m}^N p_i(l_i+y_i)<l_N$. Let $r:=\a l_N$, $0<\a<1$. Then
\begin{equation}\label{f28}
a=\sum_{i=m}^N p_i(l_i+y_i)+\a l_N,\ \ 0<\a<1,\ \ 0\leq p_i\leq k_i-1.
\end{equation}
For $a\in[0,l_N)$ this equality is valid as well with $p_i\equiv0$ and $0\leq\a<1$.

Thus, every number $a$ in the interval $[0,l_0)$ can be (uniquely) represented either in the form \eqref{f27} or in the form \eqref{f28} for a suitable $m\in[1,N]$. Let $J$ be an interval in $\R^1$ of length $l_i+y_i$ for some $i\in[1,N]$. If $J$ intersects only one of the intervals $E_n^{(i)}$, then $\nu(J)\leq\nu(E_n^{(i)})$. Otherwise, $J$ intersects two successive intervals $E_n^{(i)}$ and $E_{n+1}^{(i)}$. The distance between them is at least $y_i$. Hence, $\nu(E_n^{(i)}\setminus J)\geq\nu(J\cap E_{n+1}^{(i)})$, and again we have
$$
\nu(J)=\nu(J\cap E_{n+1}^{(i)})+\nu(J\cap E_{n}^{(i)})\leq\nu(E_n^{(i)}\setminus J)+\nu(J\cap E_{n}^{(i)})=\nu(E_n^{(i)})=\xi(l_i)=\xi(l_i+y_i).
$$
If $J$ is an interval in $\R^1$ of length $\a l_N,\ 0<\a<1$, then obviously $\nu(J)\leq\a\xi(l_N)$.

Now we consider an arbitrary interval $I\subset\R^1$ of length $a\in[0,l_0)$. If $a$ satisfies \eqref{f27}, then
$$
\nu(I)\leq\sum_{i=m}^M p_i\xi(l_i+y_i)=\xi\bigg(\sum_{i=m}^M p_i(l_i+y_i)\bigg)=\xi\bigg(\sum_{i=m}^M p_i(l_i+y_i)-y_M+r\bigg)=\xi(a).
$$
The case when $a$ satisfies \eqref{f28} is handled analogously.

Combining \eqref{f25} and \eqref{f26} we see that
$$
\f(a)\geq\nu(I) \text{ for any interval $I$ of length }a,\ a\ge0.
$$

By \eqref{f24}, $h(0)=\f(0)=0$, and by the definition of $L$ (see \eqref{f13}) and \eqref{f24'}), $$
h^{1/d}(l_m)\geq L^{1/d}(k_0\cdots k_m)^{-1}=L^{1/d}\f(l_m),\ m=1,\dots N.
$$
Since the function $h^{1/d}(t)$ is concave, and the function $L^{1/d}\f(t)$ is linear on each of the intervals $[0,l_N],\ [l_m,l_{m-1}], m=N,N-1,\dots,1$, we see that the graph of $h(t)$ lies above the line segments that make up the graph of $L^{1/d}\f(t)$, that is
$$
h^{1/d}(t)\geq L^{1/d}\f(t) \text{ as }0\leq t\leq l_0.
$$
For $t>l_0$ this inequality is obvious.

Consider now a cube $K$ of the form $K=I_1\times\cdots\times I_d$, where $I_1,\dots,I_d$ are intervals of length $a$. Then $\mu(K)=\nu(I_1)\cdots\nu(I_d)\leq[\f(a)]^d$. Hence,
$$
h(a)\geq L[\f(a)]^d\geq L\mu(K).
$$
As in the proof of Theorem \ref{th11}, we immediately obtain the inequality $\Mh(E_N)\geq L$. The reverse inequality is obvious -- see the proof of Theorem \ref{th11}.
\end{proof}

\begin{remark}\label{rem21} If in the definition of the Hausdorff content $\Mh$ we further assume that the coverings are formed exclusively by cubes with side lengths $a_i\leq l_P$ with some $P\in[0,N]$, then in the Theorems \ref{th11}, \ref{th12} we can set $L=\min_{P\leq j\leq N}(k_0\cdots k_j)^dh(l_j)$.
\end{remark}
\begin{proof} It suffices to note that, given this additional condition, the proofs of the Theorems \ref{th11}, \ref{th12} involve only those values of $m$ for which $m-1\geq P$.
\end{proof}

\section{Proof of Theorem \ref{th13}}\label{sect3}

\begin{proof}[{\bf Proof of Theorem \ref{th13}}] The upper bounds in \eqref{f15} -- \eqref{f18} follow from the arguments similar to those used in the proof of Theorem \ref{th11}.

To prove the lower bounds, consider an at most countable covering of the set $E$ by {\it open} cubes $K_i$ with edge length $a_i$. Since $\bigcup_iK_i$ is open and $E$ is a compact set, there exists $\D>0$ such that the $\D$-neighborhood of $E$ is contained in $\bigcup_iK_i$. Hence, there is $N$ for which $E_N\subset\bigcup_iK_i$. By Theorems \ref{th11}, \ref{th12},\footnote{Let us explain why we can also apply Theorems \ref{th11}, \ref{th12} to coverings by open cubes $K_i$. Indeed, if there exists a covering of $E_N$ by open cubes for which the inequality $\sum_ih(a_i)<3^{-d}L$ or $<L$ holds, then there also exists a covering by closed cubes with the same property, which contradicts Theorems \ref{th11}, \ref{th12}, respectively.} $\sum_ih(a_i)\geq QL\geq QL_1$, where $Q=3^{-d}$ or $Q=1$, respectively. Hence, $\Mh(E)\geq QL$, and we get the lower bounds in \eqref{f15}, \eqref{f17}.

Now we prove the lower bounds in \eqref{f16} and \eqref{f18}. First we consider the case $L_2<\infty$. Fix $\e>0$. There is $P\in\N$ such that $(k_0\cdots k_j)^dh(l_j)>L_2-\e$ as $j\geq P$. Choose $\d,\ 0<\d\leq l_P$. Again, consider a covering of the set $E$ by {\it open} cubes $K_i$, but this time with an additional condition $a_i\leq\d$. As above, we can choose $N>P$ for which $E_N\subset\bigcup_iK_i$. By Remark \ref{rem21},
$$
\sum_ih(a_i)\geq Q\min_{P\leq j\leq N}(k_0\cdots k_j)^dh(l_j)>Q(L_2-\e),\text{ where }Q=3^{-d}\text{ or }Q=1.
$$
Hence, $\Hh(E)\geq Q(L_2-\e)$. Since $\e$ was chosen arbitrarily, we get the lower bounds in \eqref{f16} and \eqref{f18}.

If $L_2=\infty$, we fix any $L'>0$ and apply exactly the same arguments as above without choosing $\e$ and using $L'$ in place of $L_2-\e$. We get $\sum_ih(a_i)\geq QL'$ for every $L'>0$, which means that $\Hh(E)=\infty$.
\end{proof}

Let us show that condition \eqref{f12} in Theorems \ref{th12} and \ref{th13} is insufficient even for self-similar sets in the case $d=1$.

\begin{definition}\label{ex31} Let $l_0=1,\ k_j\equiv3,\ l_j=5^{-j},\ j=1,2,\dots$ Then $y_j=5^{-j}$. On each interval $[l_m,\,l_{m-1}]=[5^{-m},\,5\cdot5^{-m}],\ m=1,2,\dots$, we define $h(x)$ by
\begin{equation*}
h(x)=\begin{cases}
			3^{-m}+\frac13(\frac35)^{-m}(x-5^{-m}), & 5^{-m}\leq x<\frac52 5^{-m},\\
            (\frac35)^{1-m}x, & \frac52 5^{-m}\leq x\leq5\cdot5^{-m}.
		 \end{cases}
\end{equation*}
One can easily see that $h(x)$ is continuous, increasing, and satisfies \eqref{f12}. Fix $m\geq1$. For each of $3^{m-1}$ intervals $E_j^{(m-1)}$, we cover first two of three intervals $E_i^{(m)}\subset E_j^{(m-1)}$ by one interval $K_{i_1}$ of length $a_{i_1}=3\cdot5^{-m}$, and the remaining interval $E_i^{(m)}\subset E_j^{(m-1)}$ by the interval $K_{i_2}$ of length $a_{i_2}=5^{-m}$. For the covering of $E^{(m)}\cap E_j^{(m-1)}$ we have
$$
h(a_{i_1})+h(a_{i_2})=(\tfrac35)^{1-m}3\cdot5^{-m}+3^{-m}= 3^{1-m}(\tfrac35+\tfrac13)=\tfrac{14}{15}\,3^{1-m}.
$$
Thus, for the covering of $E^{(m)}=E_m$ we have
$\sum_ih(a_i)=3^{m-1}\cdot3^{1-m}\cdot\tfrac{14}{15}=\tfrac{14}{15}$. Hence, $\Hh(E)\leq\tfrac{14}{15}$ and $\Mh(E_N)\leq\tfrac{14}{15}$ for each generation $E_N$. At the same time, $$L=L_1=L_2=3^jh(5^{-j})=3^j3^{-j}=1.$$
\end{definition}


\begin{thebibliography}{XXX}

\bibitem{AH} D.~R.~Adams, L.~I.~Hedberg, {\it Function spaces and potential theory}. Grundlehren der Mathematischen Wissenschaften
[Fundamental Principles of Mathematical Sciences], {\bf 314}. Springer-Verlag, Berlin, 1996.

\bibitem{Ca} L.~Carleson, {\it Selected problems on exceptional sets}, Van Nostrand, Princeton, NJ-Toronto, ON-London: 1967.

\bibitem{E1} V. Eiderman, {\it On the comparison of Hausdorff measure and capacity}, Algebra i Analiz {\bf 3} (1991), no.~6, 173--188 (in Russian). English transl: St. Petersburg Math. J. {\bf 3} (1992), no.~6, 1367--1381.

\bibitem{FRW} D.~Feng, H.~Rao, J.~Wu,
{\it The net measure properties of symmetric Cantor sets and their applications},
Progr. Natur. Sci. (English Ed.) {\bf 7} (1997), no.~2, 172--178.

\bibitem{FWW} D.~Feng, Z.~Wen, J.~Wu,
{\it Some dimensional results for homogeneous Moran sets},
Sci. China Ser. A {\bf 40} (1997), no.--5, 475--482.

\bibitem{MH} V.~G.~Maz'ya, V.~P.~Khavin,
{\it Non-linear potential theory}, Uspekhi Matem. Nauk {\bf 27} (1972), no.~6(168), 67--138 (in Russian). English transl: Russian Math. Surveys {\bf 27} (1972), no.~6, 71--148.

\bibitem{Q} C.~Qu, {\it Hausdorff measures for a class of homogeneous Cantor sets}, Acta Math. Appl. Sin. (Engl. Ser.) {\bf 29} (2013), no.~1, 117--122.

\bibitem{QRS} C.~Qu, H.~Rao, W.~Y.~Su,
{\it Hausdorff measures of homogeneous Cantor set},
Acta Math. Sinica. English Series {\bf 17} (2001), no.~1, 15--20.

\bibitem{QZ}  C.~Qu, Z.~Zhou, {\it Hausdorff measures for a class of homogeneous Moran sets}, Nonlinear Anal. {\bf 65} (2006), no.~2, 442--447.

\end{thebibliography}
\end{document}